\documentclass[a4paper,11pt,reqno]{article}
\usepackage{arxiv}

\usepackage[utf8]{inputenc} 
\usepackage[T1]{fontenc}    
\usepackage{hyperref}       
\usepackage{amsmath,amssymb,amsthm}
\usepackage{url}            
\usepackage{booktabs}       
\usepackage{amsfonts}       
\usepackage{nicefrac}       
\usepackage{microtype}      
\usepackage{lipsum}
\usepackage{graphicx}

\newtheorem{thm}{Theorem}[section]

\allowdisplaybreaks[2]
\newtheorem{theorem}{Theorem}[section]
\theoremstyle{remark}
\newtheorem{remark}[theorem]{Remark}
\newcommand{\R}{\mathbb R}
\newcommand{\Acal}{\mathcal A}
\newcommand{\norm}[1]{\left\lVert#1\right\rVert}
\newcommand{\dist}{\operatorname{dist}}

\title{Regularity of the global attractor for reaction-diffusion transport of oxygen in a core--shell geometry}

\author{
Sahat Pandapotan Nainggolan\\
Hydrography Research Group, Faculty of Earth Sciences and Technology, Bandung Institute of Technology, Indonesia
\And
Ahmad Mohiuddin\\
Department of Bioengineering, School of Engineering, The University of Tokyo, Japan
\And
Yuma Nakamura\\
Division of Mathematical and Physical Sciences, Kanazawa University, Japan
\And
Hirofumi Notsu\\
Faculty of Mathematics and Physics, Kanazawa University, Japan
\And
Thomas Geert de Jong\thanks{This author is the corresponding author of this manuscript.}\\
Temple University, Japan Campus, Japan\\
\texttt{t.g.de.jong.math@gmail.com}
}

\begin{document}
\maketitle
\begin{abstract}
We study the long-time behavior of a reaction--diffusion equation for
oxygen transport in a cellular core and a protective shell with different
diffusivities. For a globally bounded, globally Lipschitz reaction
operator, without monotonicity, we prove the existence of a connected
global attractor. The attractor is compact in the domain of the
diffraction Laplacian and attracts every bounded subset of $L^2$ in
the graph norm, equivalently in the piecewise $H^2$ norm. The proof
combines eigenfunction estimates with temporal H\"older continuity to
obtain a pointwise absorbing bound and continuity of the solution
operator into this domain. No differentiability of the reaction
operator is required.
\end{abstract}


\section{Introduction}
The viability of cells enclosed in a protective capsule depends on the
balance between oxygen diffusion and consumption. King et al.
\cite{KING19,KING20} modeled this balance in a spherical core--shell
geometry, and King and Beckman \cite{king2022coupled} subsequently
considered coupled oxygen and glucose transport. For the scalar oxygen
model, de Jong and Sterk \cite{JON2021topological} proved existence of
viable stationary profiles. On general core--shell domains, de Jong
et al.~\cite{de2025reaction} established well-posedness and stability
under monotonicity assumptions, while Nakamura et al.~\cite{nak2024}
proved global well-posedness for bounded Lipschitz reactions without
monotonicity.
\par
We establish compactness of the long-time dynamics for the latter
class of reactions. The natural spatial domain is that of the
diffraction Laplacian: concentrations and diffusive fluxes are
continuous at the interface, while second spatial derivatives are
controlled separately in the core and shell. We prove that the global
attractor is compact in this domain and attracts bounded $L^2$ sets
in its graph norm. Our argument combines an eigenfunction expansion
with the standard theory of global attractors
\cite{robinson2001infinite}. The key estimate subtracts the terminal
reaction value in the variation-of-constants formula, giving
pointwise control of the diffraction Laplacian without differentiating
the reaction operator.
\section{Diffraction Laplacian and main result}\label{sec:setting}
Let $\Omega\subset\R^N$, $N\ge2$, be a bounded connected $C^2$ domain,
and let $\Omega_1\Subset\Omega$ be a $C^2$ subdomain. Set
$\Omega_2=\Omega\setminus\overline{\Omega_1}$ and
$S=\partial\Omega$ and $\Gamma=\partial\Omega_1$. For a function $v$ on $\Omega$
we write $v_i=v|_{\Omega_i}$, $i=1,2$. The diffusion coefficient is piecewise constant, $b=b_i>0$
on $\Omega_i$. On $\Gamma$, use the single normal $\nu$ pointing
from $\Omega_1$ into $\Omega_2$, and write
\[
  [v]_\Gamma = v_2|_\Gamma - v_1|_\Gamma
  ,\qquad [b\partial_\nu v]_\Gamma = b_2\,\partial_\nu v_2|_\Gamma - b_1\,\partial_\nu v_1|_\Gamma.
\]
\begin{figure}[htp]
    \centering
    \includegraphics[width=6cm]{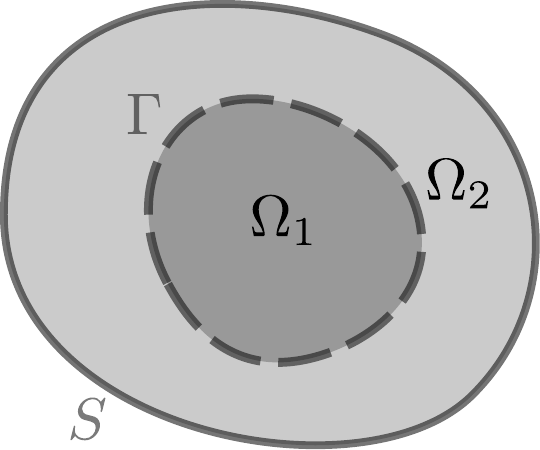}
    \caption{Core-shell geometry of $\Omega$: The full domain is given by $\Omega$ which contains the open domains $\Omega_1, \Omega_2$, indicated by the gray areas. The boundary of $\Omega_1$ is $\Gamma$ which is represented by the dashed line. The boundary of $\Omega$ is $S$ which is represented by the continuous gray line.}
    \label{fig:coreshell}
\end{figure}
Put $H=L^2(\Omega)$ and $V=H_0^1(\Omega)$, and denote the norm and
inner product of $H$ by $\norm{\cdot}$ and $(\cdot,\cdot)$.
Define the positive \emph{diffraction Laplacian} $A$ by
\begin{equation}\label{eq:domain}
 \begin{aligned}
 D(A)&=\{v\in V:v_i\in H^2(\Omega_i)\ (i=1,2),\quad
                     [b\partial_\nu v]_\Gamma=0\},\\
 (Av)|_{\Omega_i}&=-b_i\Delta v_i,\qquad i=1,2.
 \end{aligned}
\end{equation}
The condition $v\in V$ incorporates the zero trace on $S$ and
continuity across $\Gamma$. By piecewise elliptic regularity
\cite[Section~3]{de2025reaction}, this is the operator associated with
the symmetric coercive form
$a(v,w)=\int_\Omega b\nabla v\cdot\nabla w\,dx$ on $V$.
Thus $A$ is positive and self-adjoint, and $V\Subset H$ implies that
its inverse is compact. Accordingly, $A$ has an orthonormal
eigenbasis $(w_j)$ of $H$ with $Aw_j=\lambda_jw_j$ and
$0<\lambda_1\le\lambda_2\le\cdots\to\infty$.
We use the equivalent norms
\begin{equation}\label{eq:norms}
 \norm{v}_V^2=a(v,v)=\norm{A^{1/2}v}^2,
 \qquad \norm{v}_{D(A)}=\norm{Av},
\end{equation}
where $D(A^{1/2})=V$. The latter norm is equivalent to the usual
graph norm because $\lambda_1>0$. Moreover,
\begin{equation}\label{eq:piecewise-norm}
 \norm{v}_{2,\mathrm{pw}}
 :=\left(\sum_{i=1}^2\norm{v_i}_{H^2(\Omega_i)}^2\right)^{1/2}
 \asymp\norm{Av},\qquad v\in D(A),
\end{equation}
with constants depending on the domains and diffusivities. 
Let $F:H\to H$ satisfy, for some $M,L\ge0$,
\begin{equation}\label{eq:F}
 \norm{F(v)}\le M,\qquad
 \norm{F(v)-F(w)}\le L\norm{v-w}\quad(v,w\in H).
\end{equation}
We consider
\begin{equation}\label{eq:pde}
\begin{cases}
 \partial_tu_i-b_i\Delta u_i=F(u)|_{\Omega_i}
      &\text{in }\Omega_i,\ i=1,2,\ t>0,\\
 u=0 &\text{on }S,\\
 [u]_\Gamma=[b\partial_\nu u]_\Gamma=0 &\text{on }\Gamma,\\
 u(0)=u_0\in H.
\end{cases}
\end{equation}
For the oxygen model, let $c_*>0$ be the constant exterior
concentration. The change $u=c_*-c$ transforms
$c_t-\nabla\!\cdot(b\nabla c)=-\mathbf1_{\Omega_1}q(c)$, with
$c=c_*$ on $S$, into \eqref{eq:pde} with
\begin{equation}\label{eq:reaction-example}
 F(v)(x)=\mathbf1_{\Omega_1}(x)q(c_*-v(x)).
\end{equation}
The operator \eqref{eq:reaction-example} satisfies \eqref{eq:F} whenever
$q:\R\to[0,\infty)$ is bounded, globally Lipschitz, and zero on
$(-\infty,0]$. In particular,
$q(s)=q_{\max}s_+/(k+s_+)$, where $s_+=\max\{s,0\}$ and
$q_{\max},k>0$, gives
$M=q_{\max}|\Omega_1|^{1/2}$ and $L=q_{\max}/k$.
The assumption also allows nonmonotone consumption laws.

Define the linear evolution directly by
$E(t)v=\sum_{j\ge1}e^{-\lambda_jt}(v,w_j)w_j$.
These operators are strongly continuous contractions and satisfy
$E(t+s)=E(t)E(s)$. Picard iteration on $C([0,T];H)$, followed by
iteration in time, gives a unique global solution of
\begin{equation}\label{eq:mild}
 u(t)=E(t)u_0+\int_0^tE(t-s)F(u(s))\,ds.
\end{equation}
Indeed, the integral map has Lipschitz constant at most $LT$, so a
fixed time interval with $LT<1$ works for every initial value.
Uniqueness gives the solution semigroup $S(t)u_0=u(t)$, and Gronwall's
inequality gives
\begin{equation}\label{eq:H-dependence}
 \norm{S(t)v-S(t)w}\le e^{(L-\lambda_1)t}\norm{v-w}.
\end{equation}
In particular, $(t,u_0)\mapsto S(t)u_0$ is jointly continuous in $H$.

For subsets of a normed space $X$, write
$\dist_X(B,C)=\sup_{v\in B}\inf_{w\in C}\norm{v-w}_X$.
A global attractor in $H$ is a nonempty compact set $\Acal$ such that
$S(t)\Acal=\Acal$ for $t\ge0$ and
$\dist_H(S(t)B,\Acal)\to0$ for every bounded $B\subset H$.

\begin{thm}\label{thm:main}
Under \eqref{eq:F}, the semigroup $S(t)$ has a unique global attractor
$\Acal\subset D(A)$, compact and connected in the piecewise $H^2$
topology. Moreover, for every bounded $B\subset H$,
\begin{equation}\label{eq:attraction-main}
 \lim_{t\to\infty}\sup_{u_0\in B}\inf_{a\in\Acal}
 \norm{S(t)u_0-a}_{2,\mathrm{pw}}=0.
\end{equation}
\end{thm}

\section{Proof of the main result}\label{sec:proof}
\begin{proof}[Proof of Theorem~\ref{thm:main}]
Parseval's identity and
$\lambda^\alpha e^{-t\lambda}\le(\alpha/e)^\alpha t^{-\alpha}$ give
\begin{equation}\label{eq:linear-bounds}
 \norm{E(t)}_{H\to H}\le e^{-\lambda_1t},\qquad
 \norm{A^\alpha E(t)}_{H\to H}\le c_\alpha t^{-\alpha},
 \quad\alpha=\tfrac12,1,
\end{equation}
where $c_\alpha=(\alpha/e)^\alpha$. Likewise,
$1-e^{-r}\le\sqrt r$ gives
\begin{equation}\label{eq:linear-increment}
 \norm{(E(h)-I)v}^2
 =\sum_j(1-e^{-\lambda_jh})^2|(v,w_j)|^2
 \le h\norm{v}_V^2,\qquad v\in V.
\end{equation}

Let $P_N$ denote the orthogonal projection onto
$\operatorname{span}\{w_1,\ldots,w_N\}$.
Applying $A^{1/2}$ to $P_N$ of the mild formula
\eqref{eq:mild} and using \eqref{eq:linear-bounds}, we obtain
\[
\|A^{1/2}P_Nu(t)\|
\le c_{1/2}t^{-1/2}\|u_0\|
+c_{1/2}M\int_0^t(t-s)^{-1/2}\,ds.
\]
Since the right-hand side is independent of $N$,
monotone convergence of the spectral series shows that
$u(t)\in D(A^{1/2})=V$ and
\begin{equation}\label{eq:V-local}
 \|u(t)\|_V
 \le c_{1/2}t^{-1/2}\|u_0\|
       +2c_{1/2}M\sqrt t,\qquad t>0.
\end{equation}
The integrability of $r^{-1/2}$ justifies this passage and proves
$u(t)\in V$ at every positive time. Applying the same estimate over
$[t-1,t]$, with $\norm{u(t-1)}\le R_H$, yields
\begin{equation}\label{eq:V-absorbing}
 \norm{u(t)}_V\le c_{1/2}(R_H+2M)=:R_V,
 \qquad t\ge t_B+1.
\end{equation}
Finally, \eqref{eq:linear-increment} implies that
\begin{equation}\label{eq:time-bound}
 \norm{u(s+h)-u(s)}\le\sqrt h\norm{u(s)}_V+Mh,
 \qquad s>0,\quad0\le h\le1.
\end{equation}
Together with \eqref{eq:V-local}, this gives uniform $V$ bounds and
temporal $1/2$-H\"older bounds in $H$ on compact positive-time intervals
for initial values in any bounded subset of $H$. Moreover, with
$C_T=R_V+M$, for $t\ge t_B+1$ we have
\begin{equation}\label{eq:eventual-bounds}
 \norm{u(t)}\le R_H,\qquad \norm{u(t)}_V\le R_V,\qquad
 \norm{u(t+h)-u(t)}\le C_T\sqrt h\quad(0\le h\le1).
\end{equation}

We next establish positive-time regularity and a uniform absorbing
bound in $D(A)$. Fix $t>0$, let $g(s)=F(u(s))$, and choose
$0<\delta\le\min\{1,t/2\}$.
Restarting \eqref{eq:mild} at $t-\delta$ and adding
and subtracting $g(t)$ gives
\begin{align}\label{eq:split}
u(t)={}&E(\delta)u(t-\delta)
+A^{-1}(I-E(\delta))g(t)\notag\\
&+\int_0^\delta E(r)[g(t-r)-g(t)]\,dr.
\end{align}
The first two terms belong to $D(A)$.
Moreover, the temporal Hölder estimate and
\eqref{eq:F} yield
\[
\|AE(r)[g(t-r)-g(t)]\|
\le c_1LCr^{-1/2},
\]
where $C$ is uniform on compact positive-time
intervals for bounded sets of initial data.
Since $r^{-1/2}$ is integrable at zero,
closedness of $A$, applied to the truncated
integrals over $[\varepsilon,\delta]$, shows
that $u(t)\in D(A)$ and
\begin{align}\label{eq:Au}
Au(t)={}&AE(\delta)u(t-\delta)
+(I-E(\delta))g(t)\notag\\
&+\int_0^\delta AE(r)[g(t-r)-g(t)]\,dr.
\end{align}


In the absorbing regime, take $\delta=1$ and
$t\ge t_B+2$. Then $t-r\ge t_B+1$ for
$0\le r\le1$, so \eqref{eq:Au} and the preceding
bounds yield
\begin{equation}\label{eq:RD}
 \norm{Au(t)}
 \le c_1R_H+M+2c_1LC_T=:R_D,
 \qquad t\ge t_B+2.
\end{equation}
Here we used $\norm{I-E(1)}_{H\to H}\le1$.
The constant $R_D$ is independent of the
initial data, and hence every bounded subset
of $H$ is eventually mapped into a bounded
subset of $D(A)$.

To prove continuity of $S(t):H\to D(A)$ for $t>0$,
let $u_{0,n}\to u_0$ in $H$ and write
$u_n(s)=S(s)u_{0,n}$ and $u(s)=S(s)u_0$.
By \eqref{eq:H-dependence}, $u_n\to u$ uniformly
in $H$ on compact time intervals. Fix $t>0$ and use the same $\delta$ in
\eqref{eq:Au} for all $n$.
The first two terms converge in $H$ by
boundedness of $AE(\delta)$ and $I-E(\delta)$,
and the Lipschitz continuity of $F$.
The integrands in the last term converge
pointwise for $r>0$, while their differences
are bounded in norm by $2c_1LCr^{-1/2}$,
where $C$ is independent of $n$.
Since $r^{-1/2}$ is integrable, dominated
convergence yields
\[
AS(t)u_{0,n}\to AS(t)u_0
\qquad\text{in }H.
\]
Thus $S(t):H\to D(A)$ is continuous.

The semigroup property and continuity of
$S(\delta):H\to D(A)$ for every $\delta>0$
also imply
\[
u\in C((0,\infty);D(A)).
\]
Indeed, for $t>\delta$,
$u(t)=S(\delta)u(t-\delta)$.

To construct the attractor, recall that $B_H$ is
forward invariant. Applying \eqref{eq:V-local}
over an interval of length one gives
\[
\|S(t)u_0\|_V\le R_V,
\qquad u_0\in B_H,\quad t\ge1.
\]
Since $V\Subset H$, the set
\[
K_1=\overline{\bigcup_{t\ge1}S(t)B_H}^{\,H}
\]
is compact in $H$. It is also absorbing, because
$B_H$ absorbs every bounded subset of $H$.
The compact absorbing-set theorem
\cite{robinson2001infinite} therefore yields
a unique global attractor
\begin{equation}\label{eq:omega}
\Acal=\bigcap_{s\ge1}K_s,\qquad
K_s=\overline{\bigcup_{t\ge s}S(t)B_H}^{\,H}.
\end{equation}

Since $B_H$ is convex and $S$ is jointly
continuous, each $K_s$ is connected.
The sets $K_s$ are nested, nonempty, and
compact, so $\Acal$ is connected in $H$.

Finally, strict invariance gives
$\Acal=S(1)\Acal$. Since
$S(1):H\to D(A)$ is continuous,
$\Acal$ is compact and connected in $D(A)$. Moreover, compactness of $\Acal$ and continuity
of $S(1):H\to D(A)$ imply that for every
$\varepsilon>0$ there exists $\delta>0$
such that
\[
\|v-a\|<\delta,\quad a\in\Acal
\quad\Longrightarrow\quad
\|S(1)v-S(1)a\|_{D(A)}<\varepsilon.
\]
Since $\Acal$ attracts every bounded $B\subset H$
in the $H$ norm and $S(1)\Acal=\Acal$, it follows that
\[
\dist_{D(A)}(S(t)B,\Acal)\to0
\qquad(t\to\infty).
\]
The norm equivalence \eqref{eq:piecewise-norm}
then gives \eqref{eq:attraction-main}.

\end{proof}


\begin{samepage}
\begin{remark}[Spatial regularity and the monotone case]
If $b_1\ne b_2$, continuity of flux permits a jump in the normal
derivative. Nonzero interface flux is therefore incompatible with
global $H^2(\Omega)$ regularity; the natural conclusion is
\eqref{eq:piecewise-norm}.
If, additionally, $(F(v)-F(w),v-w)\le0$ for all $v,w\in H$,
the difference equation gives
$\norm{S(t)v-S(t)w}\le e^{-\lambda_1t}\norm{v-w}$.
Strict invariance then forces $\Acal$ to have zero diameter, so it is
a single equilibrium. This recovers the monotone setting considered
in \cite{de2025reaction}.
\end{remark}
\end{samepage}

\section{Acknowledgement}
This research was initiated during the Dynamical Systems Study Group
2025 and supported by JST CREST grant JPMJCR2014.
We thank Oussama Ounissi and Mohammad Zaman for helpful comments.
During this project, Thomas Geert de Jong was also affiliated with Kanazawa University and Duke Kunshan University. 
ChatGPT Sol 6.1 was used to reduce the original proof and polish the text.

\end{document}